\documentclass[a4paper,12pt]{article}
\usepackage{hyperref}
\hypersetup{
	colorlinks=true,
	linktoc=all,
	linkcolor=black,
	citecolor=blue,
}
\usepackage{tikz}
\usetikzlibrary{positioning, shapes.geometric}
\usepackage{cite}
\usepackage{setspace}
\usepackage{amsmath}
\usepackage{amssymb,amsthm}
\usepackage{latexsym}
\usepackage{amsfonts}

\newtheorem{theorem}{Theorem}[section]
\newtheorem{lemma}[theorem]{Lemma}

\newtheorem{problem}[theorem]{Problem}

\newtheorem{remark}[theorem]{Remark}

\newcommand{\RC}{R^{1\mathrm{C}}}
\newcommand{\floor}[1]{\left\lfloor #1\right\rfloor}
\newcommand{\ceil}[1]{\left\lceil #1\right\rceil}

\title{A problem on path-matching Ramsey numbers}
\date{}
\author{
	Aofei Hu\footnote{College of Mathematical Sciences, Harbin Engineering University, Harbin 150001, China. Email: {\tt haf@hrbeu.edu.cn}.}
	\hspace{2cm} 
	Ye Wang\footnote{Corresponding author. College of Mathematical Sciences, Harbin Engineering University, Harbin 150001, China. Email: {\tt ywang@hrbeu.edu.cn}. Supported in part by NSFC (No. 12471323).}
}

\begin{document}
\begin{spacing}{1}
\maketitle
\begin{abstract}
A path-matching is a vertex-disjoint union of nontrivial paths.
Let $R_r^{\mathrm{PM}}(p)$ be the least integer $n$ such that
every $r$-coloring of the edges of $K_n$ contains a monochromatic
path-matching covering at least $p$ vertices.
DeBiasio, Gy\'arf\'as and S\'ark\"ozy
[\mbox{\emph{J.\ Combin.\ Theory Ser.\ B}} \textbf{146} (2021)]
determined these numbers for $p\equiv1\pmod3$ and asked for
the values in the other two residue classes.
We prove that
$R_r^{\mathrm{PM}}(3m+2)=(r+2)m+2$
for all integers $m\ge1$ and $r\ge2$, and that
$R_r^{\mathrm{PM}}(3m)
=r(m-1)+\left\lfloor\frac{1+\sqrt{8r+1}}{2}\right\rfloor+1$
for all integers $m\ge2$ and $r\ge2m(4m-1)$.
The latter bound on $r$ is best possible for every $m\ge2$.
\end{abstract}
		

\section{Introduction}
A path-matching is a vertex-disjoint union of nontrivial paths,
and its order is the number of vertices it covers.
For integers $r\ge2$ and $p_1,\ldots,p_r\ge2$, let
$R^{\mathrm{PM}}(p_1,\ldots,p_r)$ be the smallest integer $n$
such that every $r$-coloring of the edges of $K_n$ contains
a monochromatic path-matching of color $i$ and order at least
$p_i$ for some $i\in[r]$.
When $p_1=\cdots=p_r=p$, we write $R_r^{\mathrm{PM}}(p)$.

Burr and Roberts~\cite{BR} proved that
$R^{\mathrm{PM}}(p,p)=\ceil{\frac{4p}{3}}-1$
for every integer $p\ge2$.
Faudree and Schelp~\cite{FS} extended this result to the
off-diagonal case, showing that
$R^{\mathrm{PM}}(p,q)=p+\ceil{\frac q3}-1$
for all integers $p\ge q\ge2$.
In the multicolor case, DeBiasio, Gy\'arf\'as and S\'ark\"ozy
established the following general bounds.
		
		\begin{theorem}[{DeBiasio, Gy\'arf\'as and S\'ark\"ozy~\cite{DGS}}]
			\label{thm:dgs-bounds}
			For all integers $r\ge2$ and $p_1\ge\cdots\ge p_r\ge2$,
			\[
			p_1-(r-1)+\sum_{i=2}^r\ceil{\frac{p_i}{3}} \le R^{\mathrm{PM}}(p_1,\ldots,p_r) \le \ceil{p_1-\frac r3+\sum_{i=2}^r\frac{p_i}{3}}.
			\]
		\end{theorem}

DeBiasio, Gy\'arf\'as and S\'ark\"ozy proved that the lower bound in 
Theorem~\ref{thm:dgs-bounds} is sharp for the diagonal Ramsey
number $R_r^{\mathrm{PM}}(p)$ if $p\equiv1\pmod3$.
For the remaining two residue classes of $p$,
they posed the following problem.
		
		\begin{problem}[{DeBiasio, Gy\'arf\'as and S\'ark\"ozy~\cite{DGS}}]
			\label{prob:dgs}
			For integers $r\ge5$ and $p\ge6$ with $p\equiv0$ or $2\pmod3$, determine $R_r^{\mathrm{PM}}(p)$ exactly.
		\end{problem}
		
In this note, we show that the lower bound in Theorem~\ref{thm:dgs-bounds} is also sharp if $p\equiv2\pmod3$,
settling this case of Problem~\ref{prob:dgs}.

\begin{theorem}
    \label{thm:two-mod-three}
    For all integers $m\ge1$ and $r\ge2$,
$R_r^{\mathrm{PM}}(3m+2)=(r+2)m+2.$
\end{theorem}

For the case $p\equiv0\pmod3$,
we determine
$R_r^{\mathrm{PM}}(3m)$ for $m\ge2$ and $r\ge2m(4m-1)$.
The threshold on $r$ is best possible for every $m\ge2$,
since the formula below fails at $r=2m(4m-1)-1$,
as shown in Remark~\ref{rem:divisible-sharpness}.

\begin{theorem}
    \label{thm:divisible}
    For all integers $m\ge2$ and $r\ge2m(4m-1)$,
$R_r^{\mathrm{PM}}(3m)
    =r(m-1)+\floor{\frac{1+\sqrt{8r+1}}{2}}+1.$
\end{theorem}
		
\section{Proofs}
		
We collect some notation and preliminary results.
A \emph{$1$-core} is a graph of minimum degree at least one.
For integers $r\ge1$ and $q_1,\ldots,q_r\ge1$, let
$\RC(q_1,\ldots,q_r)$ be the smallest integer $n$ such that
every $r$-coloring of the edges of $K_n$ contains a $1$-core
of color $i$ and order at least $q_i$ for some $i\in[r]$.
We write $\RC_r(q)$ if $q_1=\cdots=q_r=q$.
Parameters equal to $1$ may be replaced by $2$ without
changing $\RC$, since every nonempty $1$-core has at least
two vertices.
The following results are due to DeBiasio, Gy\'arf\'as
and S\'ark\"ozy~\cite{DGS}.

\begin{lemma}[{DeBiasio, Gy\'arf\'as and S\'ark\"ozy~\cite{DGS}}]
    \label{lem:edge-count}
    Let $n,r\ge2$ and $q_1,\ldots,q_r\ge2$ be integers.
    If $\sum_{i=1}^r\binom{q_i-1}{2}<\binom n2$, then
    $\RC(q_1,\ldots,q_r)\le n$.
\end{lemma}

\begin{lemma}[{DeBiasio, Gy\'arf\'as and S\'ark\"ozy~\cite{DGS}}]
    \label{thm:dgs-conditional}
    Let $r\ge3$ and $p_1\ge\cdots\ge p_r\ge2$ be integers
    with $p_1\ge4$.
    If $p_1\ge2r-3-\sum_{i=2}^r
    3\left(\ceil{\frac{p_i}{3}}-\frac{p_i}{3}\right)$, then
    \[
    R^{\mathrm{PM}}(p_1,\ldots,p_r)
    =p_1-(r-1)+\sum_{i=2}^r\ceil{\frac{p_i}{3}}.
    \]
\end{lemma}

\begin{lemma}[{DeBiasio, Gy\'arf\'as and S\'ark\"ozy~\cite{DGS}}]
    \label{thm:dgs-reduction}
    For integers $r\ge2$ and $p_1,\ldots,p_r\ge2$,
    \[
    R^{\mathrm{PM}}(p_1,\ldots,p_r)
    =
    \max_{\substack{ 0\le x_i<p_i/3,\\
                  x_i\in\mathbb Z,\;i\in[r]}}
    \big\{
    \RC(p_1-3x_1,\ldots,p_r-3x_r)
    +\sum_{i=1}^r x_i
    \big\}.
    \]
\end{lemma}

The ordering condition in the original formulation of
Lemma~\ref{thm:dgs-reduction} can be omitted by relabeling
the colors.

\begin{lemma}[{DeBiasio, Gy\'arf\'as and S\'ark\"ozy~\cite{DGS}}]
    \label{prop:target-three}
    For every integer $r\ge2$,
    $\RC_r(3)=R_r^{\mathrm{PM}}(3)=\floor{\frac{1+\sqrt{8r+1}}{2}}+1.$
\end{lemma}

		We begin with the estimate on $1$-cores needed for Theorem~\ref{thm:two-mod-three}.
		
		\begin{lemma}
			\label{lem:two-mod-three-core}
			For integers $s_1,\ldots,s_r\ge 0$ with $r\ge 1$,
			let $S=\sum_{i=1}^r s_i$ and $a=\max_{1\le i\le r}s_i$.
			Then $\RC(3s_1+2,\ldots,3s_r+2)\le S+2a+2.$
		\end{lemma}
		
		\begin{proof}
If $a=0$, then $\RC_r(2)=2.$
So we may assume that $a\ge1$.
If $s_i=0$, any edge of color $i$ forms a $1$-core
of order $3s_i+2=2$.
We may therefore assume that color $i$ is unused
whenever $s_i=0$.
Let $t$ be the number of indices $i$ with $s_i>0$.
Relabel the colors so that
$a=s_1\ge s_2\ge\cdots\ge s_t\ge1$ and
$s_i=0$ for $t+1\le i\le r$.
Since colors $t+1,\ldots,r$ are unused, it suffices
to consider colors $1,\ldots,t$.
Moreover, $\sum_{i=1}^t s_i=S$.

If $t=1$, the desired bound is immediate.
If $t=2$, consider any two-coloring of $K_{3a+2}$.
If every vertex is incident with an edge of color one,
these edges form a spanning $1$-core of color one and order $3a+2$.
Otherwise, a vertex incident with no edge of color one
is the center of a spanning star, which is a $1$-core
of color two and order $3a+2$.
Hence, 
\[
\RC(3s_1+2,3s_2+2)\le3a+2\le S+2a+2.
\]
We may therefore assume that $t\ge3$.
			
			\medskip
			\noindent\textbf{Case 1: $S\ge4a$.}
			Let $n=S+2a+2$.
			Since $s_i^2\le as_i$ for every $i\in[t]$, we obtain
			\begin{align*}
    \binom n2-\sum_{i=1}^t\binom{3s_i+1}{2}
    &=\frac12\bigl[(S+2a+2)(S+2a+1)
      -9\sum_{i=1}^t s_i^2-3S\bigr]\\
    &\ge\frac12\bigl[(S+2a+2)(S+2a+1)-9aS-3S\bigr]\\
    &=\frac12\bigl[(S-a)(S-4a)+6a+2\bigr]>0,
\end{align*}
	which yields $\RC(3s_1+2,\ldots,3s_r+2)\le S+2a+2$ by Lemma~\ref{lem:edge-count}.
			
			\medskip
			\noindent\textbf{Case 2: $S\le 4a-1$.}
			Since $a+t-1\le S\le4a-1$, we obtain $t\le3a$.
			For each $i\in[t]$, let $q_i=3s_i+2$,
			and then $q_1\ge\cdots\ge q_t\ge5$ and $3\left(\ceil{\frac{q_i}{3}}-\frac{q_i}{3}\right)=1$.
			Consequently, $	2t-3-\sum_{i=2}^t3\left(\ceil{\frac{q_i}{3}}-\frac{q_i}{3}\right)
			=t-2\le3a-2<q_1.$
			Since every path-matching is a $1$-core, by Lemma \ref{thm:dgs-conditional}, we obtain
			\begin{align*}
    \RC(q_1,\ldots,q_t)
    &\le R^{\mathrm{PM}}(q_1,\ldots,q_t)
      =q_1-(t-1)+\sum_{i=2}^t\ceil{\frac{q_i}{3}}\\[-3pt]
    &=3a+2-(t-1)+\sum_{i=2}^t(s_i+1)=S+2a+2.\qedhere
\end{align*}
		\end{proof}
		
		\begin{proof}[Proof of Theorem~\ref{thm:two-mod-three}]
			For the lower bound, partition the vertices of $K_{(r+2)m+1}$
into sets $A_1,\ldots,A_r$, where $|A_1|=3m+1$ and
$|A_i|=m$ for $2\le i\le r$.
Color each edge $uv$ with $\max\{i,j\}$, where
$u\in A_i$ and $v\in A_j$.
Any path-matching of color one lies in $A_1$ and thus has
order at most $3m+1$.
For $i\ge2$, let $H$ be a path-matching of color $i$.
Every edge of $H$ has at least one endpoint in $A_i$.
Since each vertex of $H$ has degree at most two,
$H$ contains at most $2m$ vertices outside $A_i$
and hence at most $3m$ vertices in total.
Thus there is no monochromatic path-matching of order
at least $3m+2$, proving that
$R_r^{\mathrm{PM}}(3m+2)\ge(r+2)m+2$.
			
		For the upper bound, apply Lemma~2.3 with
$p_1=\cdots=p_r=3m+2$ and set $s_i=m-x_i$.
Then $0\le s_i\le m$ for every $i\in[r]$.
Let $S=\sum_{i=1}^r s_i$ and $a=\max_{1\le i\le r}s_i$.
By Lemma~2.5,
\[
    \RC(3s_1+2,\ldots,3s_r+2)
    \le S+2a+2\le \sum_{i=1}^r s_i+2m+2.
\]
Therefore, the reduction formula gives
\begin{align*}
    R_r^{\mathrm{PM}}(3m+2)
    &=rm+
    \max_{\substack{ 0\le s_i\le m,\\
s_i\in\mathbb Z,\;i\in[r]}}
    \Big\{
    \RC(3s_1+2,\ldots,3s_r+2)-\sum_{i=1}^r s_i
    \Big\}\\
    &\le rm+2m+2.\qedhere
\end{align*}
		\end{proof}

		\begin{proof}[Proof of Theorem~\ref{thm:divisible}]
		Let $N_r$ be the least integer $n\ge2$ such that
$\binom n2>r$. Then
$N_r=\floor{\frac{1+\sqrt{8r+1}}{2}}+1$.
We first show that, for all integers $m\ge2$ and $r\ge2$,
			\begin{equation}
				\label{eq:divisible-bounds}
				r(m-1)+N_r\le R_r^{\mathrm{PM}}(3m)\le r(m-1)+\max\{N_r,4m+1\}.
			\end{equation}
			By Lemma~\ref{thm:dgs-reduction} with $p_i=3m$ and $x_i=m-1$ for $i\in[r]$ and Lemma~\ref{prop:target-three}, 
we have 
\[
R_r^{\mathrm{PM}}(3m)\ge\RC_r(3)+r(m-1)=N_r+r(m-1).
\]		
			
For the upper bound in (\ref{eq:divisible-bounds}), let $c=\max\{N_r,4m+1\}$ and $\delta=\binom c2-r$.
			By definition of $N_r$, we have $\delta>0$.
			Let $x_1,\ldots,x_r$ be integers with $0\le x_i\le m-1$ for each $i\in[r]$.
			For each $i\in[r]$, let $s_i=m-1-x_i$ and $S=\sum_{i=1}^r s_i$.
			Then $0\le s_i\le m-1$ and $\sum_{i=1}^r x_i=r(m-1)-S$.
			Let $D=\binom{S+c}{2}-\sum_{i=1}^r\binom{3s_i+2}{2}$. Then
\begin{align*}
    D&= \frac12\bigl[(S+c)(S+c-1)
       -\sum_{i=1}^r(3s_i+2)(3s_i+1)\bigr]\\
     &=\frac12\bigl[S^2+(2c-1)S+c(c-1)
       -9\sum_{i=1}^r s_i^2-9S-2r\bigr]\\
     &=\binom c2-r
       +\frac12\bigl[S^2+(2c-10)S
       -9\sum_{i=1}^r s_i^2\bigr]\\
     &=\delta+\frac12\bigl[S^2+(2c-10)S
       -9\sum_{i=1}^r s_i^2\bigr].
\end{align*}

			If $S\le m-1$, then $\sum_{i=1}^r s_i^2\le S^2$, and hence $D\ge\delta+S(c-5-4S)\ge\delta>0$.
			Otherwise, $S\ge m$.
Since $s_i\le m-1$ for every $i\in[r]$, we have
$\sum_{i=1}^r s_i^2\le(m-1)S$, and hence
\[
D\ge\delta+\frac S2(S+2c-9m-1)\ge\delta>0,
\]
where the last inequality follows from $c\ge4m+1$
and $S\ge m$.
			Lemma~\ref{lem:edge-count} therefore gives $\RC(3s_1+3,\ldots,3s_r+3)\le S+c$.
			It follows that
			\begin{align*}
				&\RC(3m-3x_1,\ldots,3m-3x_r)+\sum_{i=1}^r x_i\le S+c+r(m-1)-S=r(m-1)+c.
			\end{align*}
			Taking the maximum over all such choices in Lemma~\ref{thm:dgs-reduction} proves the upper bound.
			
		Since $r\ge2m(4m-1)=\binom{4m}{2}$ and
$\binom{N_r}{2}>r$, we have $N_r\ge4m+1$.
			The two bounds in~(1) now coincide, proving the theorem.
		\end{proof}
		
		\begin{remark}
			\label{rem:divisible-sharpness}
			The bound on $r$ in Theorem~\ref{thm:divisible} is best possible for every $m\ge2$.
			To see this, let $r_0=2m(4m-1)-1$,
			and then $N_{r_0}=4m$.
			Choose a set $V$ of $3m-1$ vertices in $K_{5m-1}$.
			Color every edge within $V$ with color one and give each remaining edge a distinct color from $\{2,\ldots,r_0\}$.
			This is possible since
			$\binom{5m-1}{2}-\binom{3m-1}{2}=8m^2-3m\le r_0-1.$
			The resulting coloring contains no $1$-core of color one and order at least $3m$, and no $1$-core of any other color and order at least three.
			Thus $\RC(3m,\underbrace{3,\ldots,3}_{r_0-1})\ge5m.$
			Applying Lemma~\ref{thm:dgs-reduction} with $x_1=0$ and $x_i=m-1$ for $2\le i\le r_0$ gives
			$R_{r_0}^{\mathrm{PM}}(3m)\ge5m+(r_0-1)(m-1)=r_0(m-1)+4m+1.$
			Hence the formula in Theorem~\ref{thm:divisible}
does not hold at $r=r_0$, proving that the bound
on $r$ cannot be lowered.
		\end{remark}

\section*{Declaration on the use of AI}

Before using generative AI, the authors proved
Theorem~\ref{thm:two-mod-three} and established the formula
in Theorem~\ref{thm:divisible} for integers $m\ge2$ and
$r\ge\binom{\lceil9m/2\rceil-1}{2}$.
Building on the authors' original proof, ChatGPT (OpenAI)
generated an argument extending the validity of the latter
formula to $r\ge2m(4m-1)$.
ChatGPT was also used to assist with the language and
presentation of the manuscript.
The authors independently verified the AI-generated argument,
reviewed and revised the manuscript, and take full responsibility
for its content.

	\end{spacing}
	

\begin{thebibliography}{9}

			\bibitem{BR}
			S.~A. Burr and J.~A. Roberts,
			On Ramsey numbers for linear forests,
			\emph{Discrete Math.} \textbf{8} (1974), 245--250.
			
			\bibitem{DGS}
			L. DeBiasio, A. Gy\'arf\'as and G.~N. S\'ark\"ozy,
			Ramsey numbers of path-matchings, covering designs, and $1$-cores,
			\emph{J. Combin. Theory Ser. B} \textbf{146} (2021), 124--140.
			
			\bibitem{FS}
			R.~J. Faudree and R.~H. Schelp,
			Ramsey numbers for all linear forests,
			\emph{Discrete Math.} \textbf{16} (1976), 149--155.
			
			
			
			
		\end{thebibliography}
\end{document}